\documentclass[11pt]{amsart}
\usepackage{amsmath,amssymb,amsthm,mathtools}
\usepackage[colorlinks=true,linkcolor=blue,citecolor=blue,urlcolor=blue,pagebackref]{hyperref}

\newtheorem{thm}{Theorem}[section]
\newtheorem{conj}[thm]{Conjecture}
\newtheorem{claim}[thm]{Claim}
\theoremstyle{remark}
\newtheorem{remark}[thm]{Remark}
\numberwithin{equation}{section}
\newcommand{\C}{\mathbb C}
\newcommand{\trdeg}{\operatorname{trdeg}_{\C}}

\title[The resolvent degree of $S_n$ is at most $n-\sqrt{n}$]{The resolvent degree of the general polynomial of degree $n$ is at most $n-\sqrt{n}$}

\author{Zinovy Reichstein}
\address{Department of Mathematics\\
	University of British Columbia\\
	Vancouver, BC V6T 1Z2\\Canada}
\email{reichst@math.ubc.ca}
\thanks{{Zinovy Reichstein was partially supported by 
		an Individual Discovery Grant RGPIN-2023-03353 from the
		Natural Sciences and Engineering Research Council of Canada.}
}

\author{Federico Scavia}
\address{CNRS, Institut Galil\'ee, Universit\'e Sorbonne Paris Nord, 99 avenue Jean-Baptiste Cl\'ement, 93430 Villetaneuse, France}
\email{scavia@math.univ-paris13.fr}

\date{November 27, 2026}

\subjclass[2020]{Primary 12E05, 12F10; Secondary 12E12, 14G27}
\keywords{Resolvent degree, Hilbert's 13th problem, symmetric groups, generic polynomial, Tschirnhaus transformations}

\begin{document}
	
	\begin{abstract}
		We prove that $\mathrm{RD}(n)\leq n-2-\lfloor\sqrt{n-2}\rfloor$ for every $n\geq 5$.
	\end{abstract}
	
	\maketitle
	
	\section{Introduction}\label{sec:intro}
	
	Let $n\geq 1$, let $a_1,\dots,a_n$ be independent variables over $\C$, and set $K\coloneqq \C(a_1,\dots,a_n)$.
	The \emph{resolvent degree} $\mathrm{RD}(n)$ is the smallest integer $d\geq 0$ such that there exists a tower of finite extensions
	\[
	K=K_0\subset K_1\subset\dots\subset K_r,
	\]
	where, for every $i=1,\dots,r$, the extension $K_i/K_{i-1}$
	is obtained by adjoining a root of a polynomial in $K_{i-1}[X]$ whose coefficients generate a field of transcendence degree at most $d$ over $\C$, such that the generic polynomial of degree $n$
	\[
	X^n+a_1X^{n-1}+\dots+a_n
	\]
	has a root in $K_r$. The notion of resolvent degree was made precise by Brauer \cite{Bra1975} and, independently, by Arnold and Shimura \cite{AS1976}. More recently, Farb and Wolfson \cite{FW2019} defined the resolvent degree $\mathrm{RD}_k(G)$ of a finite group $G$ over a field $k$ of characteristic zero, and the first author \cite{Re2025} extended this definition to arbitrary algebraic groups over arbitrary fields: in this language, $\mathrm{RD}(n)=\mathrm{RD}_{\C}(S_n)$.
	
	Bring \cite{Bri1786} showed that $\mathrm{RD}(5)=1$, and Hamilton \cite{Ham1836} showed that $\mathrm{RD}(6)\leq 2$, $\mathrm{RD}(7)\leq 3$ and $\mathrm{RD}(8)\leq 4$. Klein recovered the bounds for $n=5,6,7$ using the geometry of the icosahedron and of other normal forms \cite{Kle1884, Kle1887, Kle1905}, and in \cite{Kle1879} considered equations of degree $7$ and $8$ with Galois group $\operatorname{PSL}(2,7)$. Hilbert \cite{Hil1900, Hil1927} conjectured that the bounds of Hamilton are sharp.
	
	\begin{conj}[Hilbert]\label{conj:hilbert}
		We have $\mathrm{RD}(6)=2$, $\mathrm{RD}(7)=3$ and $\mathrm{RD}(8)=4$.
	\end{conj}
	
	The equality $\mathrm{RD}(7)=3$ is the algebraic form of Hilbert's 13th problem, while the other two equalities are sometimes referred to as Hilbert's sextic and octic conjectures. All of them are still open: in fact, it is not even known whether $\mathrm{RD}(n)>1$ for some $n\geq 1$. Farb and Wolfson \cite{FW2019} showed that Conjecture~\ref{conj:hilbert} is equivalent to certain statements in classical enumerative geometry, and Farb, Kisin and Wolfson \cite{FKW2023} proved that it is equivalent to statements about congruence covers. In contrast, Edens and the first author \cite[Theorem~1.2]{ER2026} showed that all each part of Conjecture~\ref{conj:hilbert} fails in characteristic $p$ for some primes $p$. Note that some authors refer to the problem of finding $\mathrm{RD}(n)$ for arbitrary $n$ as the algebraic form of Hilbert's 13th problem, not just $n = 7$. For informal accounts of this classical topic and its history aimed at a general audience, see~\cite{Dix1993, Rei21, Orn21}.
	
	Following Dixmier \cite{Dix1993}, for every integer $r\geq 1$ we let $\mathcal{H}(r)$ be the smallest integer $n\geq 1$ such that $\mathrm{RD}(n)\leq n-r$: as proved by Hamilton \cite{Ham1836}, the value $\mathcal{H}(r)$ is finite for every $r\geq 1$. The following upper bounds on $\mathcal{H}(r)$ are known.
	\begin{itemize}
		\item[--] $\mathcal{H}(1)=1$ and $\mathcal{H}(r)=r+1$ for $2\leq r\leq 4$. The first equality is immediate. The cases $r=2,3$ follow from the fact that
		polynomials of degree at most $4$ can be solved in radicals. The case $r = 4$ follows from Bring's result \cite{Bri1786} which gives $\mathrm{RD}(5)=1$.
		\item[--] Hamilton \cite{Ham1836} gave explicit upper bounds on $\mathcal{H}(r)$ for every $r\geq 1$. These bounds were later sharpened by Sylvester and Hammond \cite{Syl1887, SH1887, SH1888}.
		\item[--] $\mathcal{H}(5)\leq 9$, by an argument sketched by Hilbert \cite{Hil1927} and by Wiman \cite{Wim1927}. Dixmier observed that both arguments have a gap \cite{Dix1993}; rigorous proofs were given by Segre \cite{Seg1945} and by Dixmier \cite{Dix1993}.
		\item[--] Brauer \cite{Bra1945} and Segre \cite{Seg1945}
		reproved the finiteness of $\mathcal{H}(r)$.
		Brauer later proved that $\mathcal{H}(r)\leq (r-1)!+1$
		for all $r\geq 4$ \cite[Theorem~1]{Bra1975}.
		\item[--] Wolfson \cite{Wol2020} turned Hilbert's sketch into a general method, proving that $\mathcal{H}(6)\leq 41$ and $\mathcal{H}(7)\leq 121$, and strengthening Brauer's bound for large $r$.
		\item[--] Building on the work of Segre, Sutherland \cite{Sut2021c} proved that $\mathcal{H}(6)\leq 21$, that $\mathcal{H}(7)\leq 109$, and that \[
		\mathcal{H}(2d^2+7d+6)\leq \frac{(2d^2+7d+5)!}{d!}\qquad\text{for all } d\geq 4.\] Heberle independently proved that $\mathrm{RD}(21)\leq 15$ \cite{Heb2021}. Building on an algorithm of Sylvester \cite{Syl1887}, Heberle and Sutherland \cite{HS2023} proved that $\mathcal{H}(13)\leq 5250199$.
		\item[--] Gómez-Gonzáles \cite{GG2025} proved that $\mathcal{H}(7)\leq 74$, $\mathcal{H}(8)\leq 211$ and $\mathcal{H}(13)\leq 3991681$.
	\end{itemize}	
	
	In this paper, we prove the following upper bound on $\mathrm{RD}(n)$.
	
	\begin{thm}\label{thm:main}
		We have $\mathrm{RD}(n)\leq n-2-\lfloor\sqrt{n-2}\rfloor$ for all $n\geq 5$.
	\end{thm}
	
	In terms of the function $\mathcal{H}$, Theorem~\ref{thm:main} gives
	\begin{equation}\label{eq:hamilton}
		\mathcal{H}(r)\leq (r-2)^2+2\qquad \text{for all } r\geq 4.
	\end{equation}
	This improves all previously known upper bounds on $\mathcal{H}(r)$ for $r\geq 6$: for example, it gives $\mathcal{H}(6)\leq 18$, $\mathcal{H}(7)\leq 27$, $\mathcal{H}(8)\leq 38$ and $\mathcal{H}(13)\leq 123$, while the best previously known upper bounds were $\mathcal{H}(6)\leq 21$, $\mathcal{H}(7)\leq 74$, $\mathcal{H}(8)\leq 211$ and $\mathcal{H}(13)\leq 3991681$; see \cite[Theorem~1.1]{GG2025}.
	
	One motivation for Theorem~\ref{thm:main} comes from the geometry of Tschirnhaus transformations. Let $X_{n,d}\subset\mathbb P^{n-1}$ be the complete intersection defined by the vanishing of the first $d$ elementary symmetric polynomials in $n$ variables. Note that $X_{n, d}$ is smooth and irreducible; see~\cite[Lemmas 9.3 and 9.4]{RY00}. The methods of Wolfson \cite{Wol2020},  Sutherland \cite{Sut2021c}, Heberle-Sutherland~\cite{HS2023} and Gómez-Gonzáles \cite{GG2025} rely on finding linear subspaces on suitable complete intersections, in a manner reminiscent of the methods used by Paranjape--Shrinivas~\cite{PS92}, Beheshti--Riedl~\cite{BR21} and Cheng~\cite{Che25} to establish unirationality of low degree hypersurfaces and complete intersections. Therefore, it is natural to ask whether the  condition that $X_{n,d}$ is Fano, that is, $d(d+1)/2<n$, is enough to ensure that $\mathrm{RD}(n)\leq n-1-d$. If this were the case, we would obtain 
	\[
	\mathcal{H}(r)\leq \binom{r}{2}+1
	\qquad\text{for all } r\geq 4.
	\]
	Theorem~\ref{thm:main} does not quite prove this, but it gives the first quadratic bound~\eqref{eq:hamilton} on $\mathcal{H}(r)$.
	
	\section{Preliminaries}\label{sec:prelim}
	
	Let $K$ be a field containing $\C$, and let $m\geq 1$ be an integer.
	Following~\cite[Definition~4.1]{Re2025}, we say that a finite extension $L/K$ has \emph{level} at most $m$ if
	there exists a tower of finite extensions
	\[
	K=K_0\subset K_1\subset\dots\subset K_r
	\]
	such that $L\subset K_r$ and, for every $i=1,\dots,r$, the extension
	$K_i/K_{i-1}$ descends to a finite extension of a subfield of
	$K_{i-1}$ containing $\C$ and of transcendence degree at most $m$
	over $\C$. We denote by $K^{(m)}$ the \emph{level $m$ closure} of $K$, that is,
	the compositum in $\overline K$ of all finite extensions of $K$
	of level at most $m$; see \cite[Definition~6.1]{Re2025}.
	We say that $K$ is \emph{closed at level $m$} if $K^{(m)}=K$.

	By \cite[Proposition~8.1(b)]{Re2025}, for every integer $n\geq 2$, the resolvent degree $\mathrm{RD}(n)=\mathrm{RD}_{\C}(S_n)$ is the smallest integer $m\geq 1$ such that every monic polynomial of degree $n$ over every field $K$ containing $\C$ which is closed at level $m$ splits over $K$.
	
	\begin{remark}\label{rem:level}
		Suppose that $K$ is closed at level $m$.
		If $\C\subset E\subset K$ is a subextension and $\trdeg E\leq m$, then
		\[\overline E=E^{(m)}\subset K^{(m)}=K,\]
		where $\overline E$ denotes the algebraic closure of $E$ in $\overline K$; see \cite[Proposition~6.3(b)]{Re2025}. In particular, $K$ is closed under taking radicals,
		and every polynomial of degree at most $m$ over $K$
		splits over $K$.
	\end{remark}

	\section{Proof of Theorem~\ref{thm:main}}\label{sec:proof}

	We argue by induction on $n$. When $n=5,6$, the result follows from the results of Bring \cite{Bri1786} and Hamilton \cite{Ham1836} discussed in the Introduction, and hence we may assume that $n\geq 7$. Set $d\coloneqq\lfloor\sqrt{n-2}\rfloor$ and $m\coloneqq n-d-2$, and observe that $m\geq d^2-d$.
	
	By \cite[Proposition~8.1(b)]{Re2025}, it suffices to show that if $K$ is a field containing $\C$ which is closed at level $m$, then every monic polynomial of degree $n$ over $K$ splits over $K$. Since $n-3-\lfloor\sqrt{n-3}\rfloor\leq m$, by the inductive hypothesis every polynomial of degree at most $n-1$ over $K$ splits over $K$.
	
	Suppose by contradiction that there exists a monic polynomial of degree $n$ over $K$ which does not split over $K$, choose such a polynomial
	\[
	f(X)=X^n+c_kX^{n-k}+\dots+c_n\in K[X],
	\]
	where $c_k\neq 0$ and $k$ is maximal, and set $c_1=\dots=c_{k-1}=0$. By the above, $f$ is irreducible. Since $K$ is closed under taking radicals, replacing $f(X)$ by $\lambda^{-n}f(\lambda X)$, where $\lambda^k=c_k$, we may assume that $c_k=1$. If $k\geq d+2$, then $f$ is defined over a subfield of $K$ of transcendence degree at most $n-k\leq m$ over $\C$, and hence splits over $K$ by Remark~\ref{rem:level}, a contradiction. Therefore $k\leq d+1$.
	
	Set $s\coloneqq k$ if $k\leq d$, and $s\coloneqq n-1$ if $k=d+1$. Let $b_0,\dots,b_s$ be indeterminates, and let
	\[
	T(X)\coloneqq\sum_{i=0}^s b_iX^i\in\C[b_0,\dots,b_s][X].
	\]
	Let $x_1,\dots,x_n$ be the roots of $f$, and write
	\[
	\prod_{i=1}^n(Y-T(x_i))=Y^n+F_1Y^{n-1}+\dots+F_n\in K[b_0,\dots,b_s][Y],
	\]
	where $F_j\in K[b_0,\dots,b_s]$ is homogeneous of degree $j$.
	
	\begin{claim}\label{claim}
		The only common zero of $F_1,\dots,F_k$ in $K^{s+1}$ is the origin.
	\end{claim}
	
	\begin{proof}
		Let $a=(a_0,\dots,a_s)\in K^{s+1}$ be a common zero of $F_1,\dots,F_k$, and consider the polynomial $T_a(X)\coloneqq\sum_{i=0}^s a_iX^i\in K[X]$. The polynomial
		\[
		g(Y)\coloneqq\prod_{i=1}^n(Y-T_a(x_i))\in K[Y]
		\]
		has the form $Y^n+u_{k+1}Y^{n-k-1}+\dots+u_n$, where $u_i\in K$ for $i=k+1,\dots,n$. If $g(Y)=Y^n$, then $g$ clearly splits over $K$, and otherwise it splits over $K$ by the maximality of $k$. In particular, $T_a(x_1)\in K$. Since $f$ is irreducible and $\deg T_a\leq s<n$, the polynomial $T_a(X)-T_a(x_1)$ must be zero. Thus $T_a$ is constant, and since $F_1(a)=-na_0=0$, we have $T_a=0$, hence $a=0$.
	\end{proof}
	
	Set $E\coloneqq\C(c_{k+1},\dots,c_{k+m})$. Since $\trdeg E\leq m$, by Remark~\ref{rem:level} we have $\overline E\subset K$. For every $j=1,\dots,k$, the coefficients of $F_j$ as a polynomial in the $b_i$ are symmetric polynomials of total degree at most $sj$ in $x_1,\dots,x_n$, and hence by the fundamental theorem of symmetric polynomials, they are linear combinations over $\C$ of monomials $c_1^{e_1}\cdots c_n^{e_n}$ satisfying
	\begin{equation}\label{eq:symmetric}
		e_1+2e_2+\dots+ne_n\leq sj.
	\end{equation}
	
	If $k\leq d$, then $s=k$ and $k^2-k\leq d^2-d\leq m$, and hence for every $j=1,\dots,k$ we have
	\[
	F_j\in\C[c_1,\dots,c_{kj}][b_0,\dots,b_k]\subset E[b_0,\dots,b_k].
	\]
	Since these are $k$ homogeneous forms of positive degrees in $k+1$ variables, they have a nonzero common zero over $\overline E$, contrary to Claim~\ref{claim}.
	
	It remains to consider the case when $k=d+1$, so that $s=n-1$ and $E=\C(c_{k+1},\dots,c_{n-1})$. By \eqref{eq:symmetric}, we have $ne_n\leq(n-1)j<nj$, so $e_n\leq j-1$. Thus we may write $F_j=\sum_{\ell=0}^{j-1}c_n^\ell F_{j,\ell}$, where the $F_{j,\ell}\in E[b_0,\dots,b_{n-1}]$ are homogeneous of degree $j$. Since $n\geq 7$ and $n\geq d^2+2$, we have
	\[
	\frac{k(k+1)}{2}=\frac{(d+1)(d+2)}{2}<n.
	\]
	Since there are at most $k(k+1)/2$ forms $F_{j,\ell}$ in $n$ variables, they have a nonzero common zero over $\overline E$, which is also a nonzero common zero of $F_1,\dots,F_k$, again contradicting Claim~\ref{claim}. \qed
	
	\begin{remark}
		If we settle for the slightly weaker bound
		\[
		\mathrm{RD}(n)\leq n-1-\lfloor\sqrt{n-1}\rfloor
		\qquad\text{for all }n\geq 5,
		\]
		which gives $\mathcal{H}(r)\leq (r-1)^2+1$ for all $r\geq 3$, the above argument can be simplified. In particular, one does not need induction on $n$, nor to consider the case $k=d+1$.
		
		Indeed, set $d\coloneqq\lfloor\sqrt{n-1}\rfloor$ and $m\coloneqq n-d-1$, and choose $K$ and $f$ as in the above proof. The normalization $c_k=1$ gives $k\leq d$, and hence $k^2-k\leq m$. Thus $s=k$, and by \eqref{eq:symmetric} the $k$ homogeneous polynomials $F_1,\dots,F_k$ in $k+1$ variables are defined over $E$ and have a nonzero common zero $a=(a_0,\dots,a_k)$ over $\overline E\subset K$.
		
		Set $T_a(X)\coloneqq\sum_{i=0}^k a_iX^i$. Since $F_1(a)=0$ and $a\neq 0$, the polynomial $T_a$ is nonconstant. By the maximality of $k$, the polynomial $\prod_{i=1}^n(Y-T_a(x_i))$ splits over $K$, so $T_a(x_i)\in K$ for every $i=1,\dots,n$. Since $k\leq d\leq m$, the polynomials $T_a(X)-T_a(x_i)$ split over $K$ by Remark~\ref{rem:level}, and hence so does $f$, a contradiction.
	\end{remark}
	
	\section*{Acknowledgments}
	
	The proof presented in this paper was developed through discussions with a publicly available large language model. We wrote the manuscript ourselves and then used AI to assist with proofreading.

\end{document}